\documentclass[11pt,reqno]{amsart}
\usepackage[T1]{fontenc}
\usepackage{lmodern,amssymb,mathtools,booktabs,microtype}
\usepackage[letterpaper,textwidth=6.35in,textheight=9.1in,centering]{geometry}
\usepackage[hidelinks]{hyperref}
\hypersetup{pdftitle={Maximum edge overlap of independent sparse random graphs via common spanning forests},
 pdfauthor={Vincent Zhu},pdfsubject={Random graphs, graph alignment and local convergence}}
\newtheorem{theorem}{Theorem}
\newtheorem{proposition}[theorem]{Proposition}
\newtheorem{corollary}[theorem]{Corollary}
\newtheorem{lemma}[theorem]{Lemma}
\newcommand{\E}{\mathbb E}
\newcommand{\Prob}{\mathbb P}
\newcommand{\Var}{\operatorname{Var}}
\newcommand{\Cov}{\operatorname{Cov}}
\newcommand{\err}{\mathcal E}
\newcommand{\arx}[1]{\href{https://arxiv.org/abs/#1}{arXiv:#1}}
\begin{document}
\title[Edge overlap of independent sparse graphs]{Maximum edge overlap of independent sparse random graphs via common spanning forests}
\author{Vincent Zhu}
\thanks{Vincent Zhu directed the research. OpenAI Codex developed the mathematical arguments
and algorithms, wrote the reference implementation and Lean formalizations, and prepared the manuscript.}
\date{22 December 2026}
\begin{abstract}
How many edges can two independent sparse random graphs share after relabelling? For two copies of $G(n,c/n)$ with
$c\ge0$ fixed, the maximum overlap divided by $n$ converges in $L^1$ to $1-q+cq^2/2$, where $q$ is the least solution of
$q=e^{c(q-1)}$ in $[0,1]$. A deterministic quadratic-time algorithm attains this limit. For independent samples from the
same bounded kernel, both the optimum and the achieved overlap differ from the graphic rank of the first input by
$O(n\log\log n/(\log n\log\log\log n))$ in mean absolute error. The algorithm reserves a small set of input pairs to
break long paths, then matches rooted trees by shape. A second deterministic quadratic-time algorithm finds common
spanning forests within $o(n)$ edges of both ranks whenever the graphs have the same locally finite local weak limit.
\end{abstract}
\maketitle

\section{Introduction and results}\label{sec:intro}
A fixed bijection between independent copies of $G(n,c/n)$ preserves only $\binom n2(c/n)^2$ edges in expectation.
Choosing it after seeing the graphs gives a linear number for fixed $c>0$. We show that the size of a maximal forest of
either input predicts the optimum to sublinear error, even when the giant component has linearly many edges outside its
spanning tree.

Our graphs are simple and undirected on $\{0,\ldots,n-1\}$. Write $e(G)$ for the edge count, $k(G)$ for the number of
components including isolated vertices, and $\rho(G)=n-k(G)$. A spanning forest is any acyclic subgraph on the full
vertex set. Its largest possible size is $\rho(G)$. For a bijection $\pi$ from $X$ to $Y$, write $\pi X$ for the
relabelled graph. Set
\[
 Z_\pi=e(\pi X\cap Y),\qquad M=\max_\pi Z_\pi,\qquad
 d=\min_\pi |E(\pi X)\triangle E(Y)|=e(X)+e(Y)-2M .
\]
Thus $d$ counts individual edge insertions and deletions. A forest $F\subseteq X$ is common under $\pi$ if $\pi
F\subseteq Y$. For large $n$ use the error scale
\[
 \err_n=\frac{n\log L}{L\log\log L},\qquad L=\log n
 \quad\text{(natural logarithms)}.
\]

\begin{theorem}[Constant expected degree]\label{thm:er}
Let $X,Y$ be independent copies of $G(n,c/n)$ for fixed $c\ge0$. Let $q$ be the least solution of $q=e^{c(q-1)}$ in
$[0,1]$. Put
\[
 \alpha(c)=1-q+\tfrac12 cq^2,\qquad
 \beta(c)=c-2\alpha(c)=c-2+2q-cq^2 .
\]
There is a deterministic algorithm on the two adjacency matrices, using $O(n^2)$ word operations and no knowledge of
$c$, which returns a bijection of overlap $Z$ satisfying
\begin{equation}\label{eq:main}
 \E|M-n\alpha(c)|+\E|Z-n\alpha(c)|+\E|d-n\beta(c)|=O_c(\err_n).
\end{equation}
Thus $M/n,Z/n\to\alpha(c)$ and $d/n\to\beta(c)$ in $L^1$ and in probability. For $c\le1$, $\alpha(c)=c/2$ and
$\beta(c)=0$. For $c>1$, $\beta(c)>0$.
\end{theorem}

\begin{samepage}
For example, at $c=2$ each graph has about $n$ edges. One can preserve about $0.8381n$ of them, and the remaining
deletions and insertions together cost about $0.3238n$. The last column below gives the limiting fraction of the first
graph's edges preserved for $c>0$, since $e(X)/n\to c/2$ in probability.
\begin{center}
\begin{tabular}{@{}rcccc@{}}
\toprule
$c$ & $q$ & $\alpha(c)$ & $\beta(c)$ & $2\alpha(c)/c$\\
\midrule
$1$   & $1.0000$ & $0.5000$ & $0.0000$ & $1.0000$\\
$1.5$ & $0.4172$ & $0.7133$ & $0.0733$ & $0.9511$\\
$2$   & $0.2032$ & $0.8381$ & $0.3238$ & $0.8381$\\
$3$   & $0.0595$ & $0.9458$ & $1.1084$ & $0.6305$\\
$5$   & $0.0070$ & $0.9931$ & $3.0137$ & $0.3973$\\
\bottomrule
\end{tabular}
\end{center}
\end{samepage}

\subsection{Two matching theorems}
Let $(\Omega,\mathcal A,\mu)$ be a probability space and $W\colon\Omega^2\to[0,C]$ a fixed symmetric product-measurable
kernel, with $C<\infty$. Generate $G_n(W)$ by drawing independent types $U_i$ of law $\mu$ and then, conditionally
independently for $i<j$, including $ij$ with probability $\min\{1,W(U_i,U_j)/n\}$. Each new sample uses fresh types and
fresh edge trials.

\begin{theorem}[Independent copies]\label{thm:kernel}
For two independent samples $X,Y$ of $G_n(W)$, the algorithm of Section~\ref{sec:direct} returns a bijection and a
common spanning forest of size $B$. Its actual overlap $Z$ satisfies $B\le Z\le M$ and
\begin{align}
 \E(\rho(X)-B)&=O_C(\err_n), &
 \E(M-\rho(X))_+&=O_C(n/\log n),\label{eq:sides}\\
 \E|Z-\rho(X)|+\E|M-\rho(X)|&=O_C(\err_n), &
 \E(M-Z)&=O_C(\err_n).\label{eq:ker}
\end{align}
Here $x_+=\max\{x,0\}$. The same bounds hold with $Y$ in place of $X$. The implied constants depend only on $C$, with
the starting order allowed to depend on $W$. The algorithm takes $O(n^2)$ word operations on every input.
\end{theorem}

We also consider pairs whose local statistics agree. Let $B_j^G(x)$ be the induced subgraph on vertices at distance at
most $j$ from $x$, rooted at $x$. Write $\nu_j(G)$ for the empirical distribution of its rooted isomorphism type as $x$
ranges over the vertices. A common locally finite local limit means that for each fixed $j$, the two distributions
converge pointwise to the same probability mass function on finite rooted balls. The requirement of total limiting mass
one rules out escape to balls of unbounded size.

\begin{theorem}[Matching from a common local limit]\label{thm:local}
A single deterministic algorithm takes two adjacency matrices and returns a bijection and a common spanning forest $F$
in $O(n^2)$ word operations. If $X_n,Y_n$ have a common locally finite local limit, then
\[ \max\{\rho(X_n),\rho(Y_n)\}-e(F_n)=o(n). \]
If the empirical frequencies converge in probability to common deterministic laws, the conclusion holds in probability,
even for dependent inputs. The algorithm requires no degree bound, limiting law or tolerance.
\end{theorem}

The two theorems answer different questions. For identical unions of triangles one can match all $n$ edges, whereas a
forest has at most $2n/3$ of them. A sparse independent second sample limits this possible gain from cycles.
Theorem~\ref{thm:local} then gives an asymptotically optimal alignment even for certain pairs with different laws, as
shown in Section~\ref{sec:types}. All approximation guarantees are additive. In particular a sublinear loss need not be
small compared with the optimum if the latter is sublinear.

\subsection{Background and method}
Bollob\'as and Riordan \cite[Theorems 2.4 and 2.5]{BR} proved linear separation in edit distance for independent
supercritical samples, including $G(n,c/n)$ for $c>1$. Their proof counts embeddings of a subgraph with more edges than
vertices. Section~\ref{sec:upper} applies this obstruction to the union of the cyclic components of an arbitrary
overlap. Counting those components separately gives a bound on the gain over rank, with no need to locate a giant
component.

Ding, Du and Gong \cite{DDG} determined the leading overlap for $p=n^{-\gamma}$ with fixed $1/2<\gamma<1$ and gave a
polynomial-time approximation scheme. Du, Gong and Huang \cite[p.~6]{DGH} describe the difficulty of determining the
constant and the algorithmic behaviour below $(\log n)/n$ when the components have many sizes. Theorem~\ref{thm:er}
addresses the regime $np=c$ fixed. For independent uniform regular graphs of fixed degree at least three, D'Ascenzo and
Michielan \cite[Theorems 1.3--1.5]{DM} obtain a surplus over $n$ of order $n/\log n$ with high probability. In the model
here even the leading term depends on the component count. Choosing a coupling of the input laws, as in Hirst
\cite{Hirst}, is a different optimization problem. There is no planted correspondence to recover in our independent
samples.

The exact largest common subgraph problem with edge objective is NP-hard even for disjoint unions of paths \cite[Section
1]{RW}. Rautenbach and Werner \cite[Theorem 2]{RW} give a polynomial-time additive $\varepsilon n$ approximation for two
forests at each fixed $\varepsilon>0$. Our inputs may have many cycles. The task is to extract forests that can be
matched while preserving nearly all of each rank. J.~Zhu \cite{JZ} obtains sharp bounds in terms of the cyclomatic
number for connected graphs indistinguishable by colour refinement. The condition in Theorem~\ref{thm:local} instead
concerns limiting frequencies at every fixed radius.

The relation between local statistics and global edit distance for bounded-degree hyperfinite families is central to the
work of Newman and Sohler \cite{NS} and Elek \cite{Elek}. In that setting, removing few edges leaves components of
bounded order. Our inputs may include expanders. We only need to keep enough edges to approach the two ranks. We use
growth from delayed sources, related to shifted shortest-path partitions \cite{MPX}, and charge one unit per retained
cell. This allows many edges between cells. Conditional expectations choose the delays while keeping the two lists of
cell types close.

For the quantitative result we can avoid the search over local parameters. Our main device is a set of disjoint edge
reservoirs. After these pairs are set aside, a spanning forest can be chosen before any reservoir is inspected. The
reserved randomness breaks long paths at low expected cost. It then takes few edits to the list of rooted pieces to
account for resampling one vertex. Section~\ref{sec:counts} uses this stability to match a growing collection of tree
shapes. Section~\ref{sec:rank} evaluates the rank by exposing all edges incident to one vertex.

Earlier versions of the matching results and the direct algorithm appeared in project notes \cite{notes}. Here we give
the arguments together, including a different construction for the local theorem and a finite rank estimate.
Section~\ref{sec:lean} describes the scope of the Lean proofs.

\section{How many extra edges can cycles contribute?}\label{sec:upper}

\begin{proposition}\label{prop:excess}
Suppose $X$ is fixed with $e(X)\le An$, and $Y$ satisfies
\begin{equation}\label{eq:thin}
 \Prob(S\subseteq E(Y))\le (C/n)^{|S|}
 \quad\text{for every set $S$ of unordered pairs of distinct vertices.}
\end{equation}
Then $D_*=(M-\min\{\rho(X),\rho(Y)\})_+$ has expectation $O_{A,C}(n/L)$. For some constant $b=b(A,C)$,
$\Prob(D_*>bn/L)=o(1)$ uniformly in $X$. The probability conclusion also holds for an independent random $X$ with
$\Prob(e(X)>An)=o(1)$.
\end{proposition}
\begin{proof}
Increase $C$ to at least one. A particular set of $s$ edges of $X$ incident to exactly $j$ vertices has at most $n^j$
injective images of those vertices. By \eqref{eq:thin}, the chance that some image embeds in $Y$ is at most $C^s
n^{j-s}$. Taking a union bound over all subsets of $E(X)$ gives
\[
 \Prob(\text{some such set embeds with }s-j>t)
 \le (2C)^{An} n^{-t}.
\]
For $t=(A\log(2C)+1)n/L$ the bound is $e^{-n}$.

Fix a bijection and let $H$ be its intersection graph in $Y$. Take the union of precisely the components of $H$
containing a cycle. If this union has $s$ edges, $j$ vertices and $a$ components, then
\[ e(H)-\rho(H)=s-j+a . \]
We have counted the preimage of this union. Also $\rho(H)\le\min\{\rho(X),\rho(Y)\}$. To bound $a$, take one simple
cycle from each of the $a$ components. With $\ell=\lfloor L/(2\log(2C))\rfloor$, at most $n/(\ell+1)$ of these
vertex-disjoint cycles are longer than $\ell$. The total number $N$ of cycles of length at most $\ell$ in $Y$ satisfies
\[
 \E N\le\sum_{h=3}^{\ell} n^h (C/n)^h
 \le \sum_{h=0}^{\ell}(2C)^h\le 2\sqrt n .
\]
Outside the exceptional event we thus have $D_*\le t+n/(\ell+1)+N$ simultaneously for all bijections. Use $D_*\le n^2$
on the exceptional event and Markov's inequality for $\Prob(N>n/L)$. The random-input statement follows by conditioning
on $X$.
\end{proof}

Conditionally independent edges with probabilities bounded by $C/n$ imply \eqref{eq:thin} by averaging. For $X=G_n(W)$,
\[ \E\exp(e(X))\le \exp((\mathrm e-1)Cn/2) \]
by conditioning on the types and using $1+x\le e^x$. Hence a suitable $A=A(C)$ gives $\Prob(e(X)>An)\le e^{-n}$.
Charging $n^2$ on this event proves the second estimate of \eqref{eq:sides}. The bound controls all permutations,
including a permutation found using every edge of both graphs.

\section{A direct algorithm for independent samples}\label{sec:direct}

We use random input edges as a source of marks without introducing any randomness into the algorithm. A marked vertex
will be isolated in the forest, even if it has small degree. The purpose of the marks is to limit how far a change of
root can affect the subsequent partition.

\subsection{Parameters and reserved pairs}
For $n=0$ use the empty map. For $n\ge1$ put
\begin{align*}
 H&=\max\{1,\lfloor\log_2 n\rfloor\},&
 a&=\max\{1,\lceil\log_2 H\rceil\},&
 b&=\max\{1,\lceil\log_2 a\rceil\},\\
 m&=\lfloor n/(8H)\rfloor,& K&=\max\{128,\lfloor H/16\rfloor\},&
 D&=\lceil10a/b\rceil .
\end{align*}
Use the closing threshold $s=1+\lfloor(K-1)/D\rfloor$. The cap $K$ bounds the order of a piece and $D$ bounds its
degrees. As $n$ tends to infinity,
\begin{equation}\label{eq:scales}
 m=\Theta(n/L),\quad K=\Theta(L),\quad D\sim 10\log L/\log\log L,
 \quad n/s=O(\err_n).
\end{equation}

Use the odd modulus $N=n$ for odd $n$ and $N=n+1$ otherwise. For each vertex $i$ reserve the pairs
\[ \mathcal R_i=\{\{i-j,i+j\}\bmod N:1\le j\le m\}, \]
omitting pairs containing the dummy label $n$ when $n$ is even. Since $2m<N$, the pairs within one reservoir have
disjoint endpoints, so at most one is omitted. The sum of the two labels determines $2i$ modulo $N$, hence determines
$i$. In particular no pair is reserved twice. For lookup multiply the sum by $(N+1)/2$ modulo $N$, reject a dummy
centre, and check that the circular distance to an endpoint is at most $m$.

\subsection{Constructing the permutation}
\begin{figure}[htbp]
\centering \setlength{\unitlength}{1pt}
\newcommand{\treevertex}[3]{\put(#1,#2){\circle{20}}\put(#1,#2){\makebox(0,0){\small #3}}}
\begin{picture}(346,98)
\linethickness{0.6pt} \multiput(46,52)(3.25,3.25){9}{\circle*{1.6}} \multiput(114,52)(-3.25,3.25){9}{\circle*{1.6}}
\multiput(232,52)(3.25,3.25){9}{\circle*{1.6}} \multiput(236,44)(4,0){16}{\circle*{1.6}} \linethickness{1.1pt}
\multiput(32,36)(84,0){2}{\line(-3,-4){12}} \multiput(44,36)(84,0){2}{\line(3,-4){12}}
\multiput(218,36)(84,0){2}{\line(-3,-4){12}} \multiput(230,36)(84,0){2}{\line(3,-4){12}} \treevertex{80}{86}{0}
\treevertex{38}{44}{1}\treevertex{122}{44}{2}
\treevertex{14}{12}{3}\treevertex{62}{12}{4}\treevertex{98}{12}{5}\treevertex{146}{12}{6} \treevertex{266}{86}{0}
\treevertex{224}{44}{1}\treevertex{308}{44}{4}
\treevertex{200}{12}{2}\treevertex{248}{12}{3}\treevertex{284}{12}{5}\treevertex{332}{12}{6}
\end{picture}
\caption{An illustrative split with $K=9$, $D=4$ and $s=3$. Cutting the dotted edges leaves two rooted triples and a
singleton per tree. The map $(0,1,4,2,3,5,6)$ in image order preserves four solid edges and also $01$. Thus $B=4$ and
$Z=5=M$, since the degree sequences rule out an isomorphism.}\label{fig:split}
\end{figure}
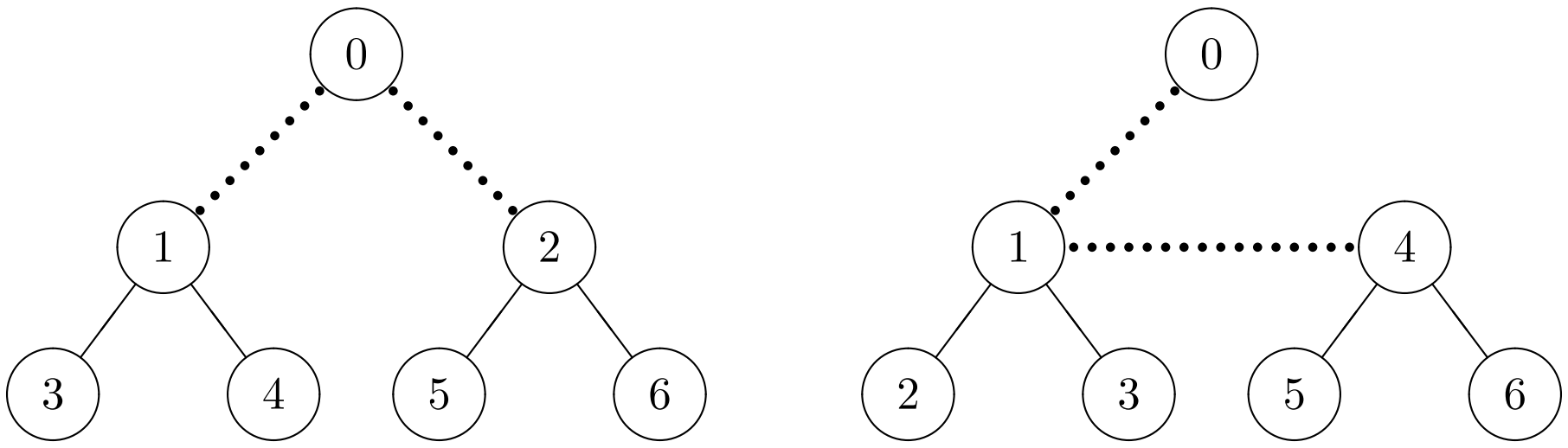

Perform the following steps on each graph $G$.
\begin{enumerate}
\item Scan the upper triangle in lexicographic order. For a present reserved
pair mark its centre and skip that edge. For every other present pair keep the edge if it joins distinct current
components. Call the resulting Kruskal forest $P$. It spans each component of the graph with reserved edges omitted,
since every rejected edge already has connected endpoints.
\item Simultaneously delete the edges of $P$ incident to marked vertices or
to vertices of degree greater than $D$ in $P$. Call the resulting forest $T$. Root each component at its smallest label.
\item Process each tree from the leaves upwards. Join a vertex to all
open pieces passed by its children, retaining the corresponding child edges. Close the result if it has at least $s$
vertices or the vertex is a root. A closed piece passes nothing to the parent. Otherwise pass the joined piece upwards
with its current vertex as root.
\item Encode a rooted piece by sorting the codes of its children,
concatenating them and enclosing them in a pair of parentheses. Keep the preorder list of labels in that same order.
Store each closed piece once. Figure~\ref{fig:split} shows a split at a small illustrative threshold.
\end{enumerate}
Use stable sorts and increasing labels for any initial choice of traversal order. Sort the two lists of closed pieces by
code. For each code pair the first copies on both sides up to the smaller multiplicity. Within each pair map the
preorder lists position by position. Pair all unused vertices in increasing order. Output the resulting permutation and
the forest formed by the matched pieces in the first graph, with all other vertices isolated.

\begin{lemma}\label{lem:split}
The output is a bijection carrying all $B$ forest edges to edges of the second graph. Every piece has order at most $K$.
With $N_\tau(G)$ the multiplicity of rooted code $\tau$ and $|\tau|$ its number of vertices,
\begin{equation}\label{eq:loss}
 \rho(X)-B\le \rho(X)-e(T_X)+n/s+
 \sum_\tau |\tau|\, |N_\tau(X)-N_\tau(Y)|.
\end{equation}
The same bound holds in the other direction.
\end{lemma}
\begin{proof}
An open piece has at most $s-1$ vertices, so every join has at most $1+D(s-1)\le K$ vertices. A closure away from a root
cuts one edge to the parent. The corresponding pieces are disjoint and each has at least $s$ vertices, giving at most
$n/s$ cuts. The pieces partition the vertices.

Balanced parentheses can be parsed uniquely into the child words. Induction on the order shows that equal codes give a
rooted isomorphism following the two preorders, and that different orders among equal children leave the code unchanged.
Thus the matched maps have disjoint domains and images and preserve every piece edge. Unmatched pieces of code $\tau$ on
the first side cost $(|\tau|-1)(N_\tau(X)-N_\tau(Y))_+$ edges. Adding these losses proves \eqref{eq:loss}.
\end{proof}

\subsection{Running time}
Use indexed arrays and words of $O(\log(n+2))$ bits, with unit-cost arithmetic on a bounded number of words. The modular
lookup takes constant time. Store an explicit component label at each vertex and a member list for each label. Each
union relabels the smaller list and appends it to the larger. Every relabelled vertex at least doubles its component
size, so there are at most $n\lfloor\log_2 n\rfloor$ label changes. All pair queries during the $O(n^2)$ scan take
constant time each, even on dense graphs.

A traversal and the degree test take linear time. At each join the code and preorder require $O(K)$ copying operations.
Use merge sort on record references. The total number of children over all joins is at most $n$, and the total number of
closed pieces is at most $n$. Thus $O(n\log(n+2))$ comparisons suffice, each using $O(K)$ symbol probes. Merging the
sorted lists and completing the permutation takes $O(nK)$ further work. This gives $O(n^2)$ overall. An optional second
matrix scan computes $Z$ exactly. Only the certified count $B$ is needed for the lower bound.

\subsection{Expected trimming cost}
In the rest of this section and Section~\ref{sec:counts} take $G=G_n(W)$ and $n$ sufficiently large. The expected number
of present reserved pairs is at most $Cm$, bounding the expected loss of rank in passing to $P$. Conditional on the
types and the unreserved edges, each vertex is marked with probability at most $Cm/n$. The degree sum of $P$ is at most
$2n$, so at most $2Cm$ edges are lost to marks in expectation.

For a vertex $v$, $\deg_G(v)$ is dominated by $\operatorname{Bin}(n-1,C/n)$. Counting one distinguished success and then
bounding the probability of at least $D$ other successes by a union bound gives
\[
 \E[\deg_G(v)\mathbf 1_{\{\deg_G(v)>D\}}]
 \le C\binom{n-2}{D}(C/n)^D\le C(\mathrm e C/D)^D .
\]
For fixed $C>0$, $D\log(D/(\mathrm e C))\sim10\log L$ by \eqref{eq:scales}. The last bound is $O_C(L^{-3})$, and is zero
for $C=0$. Since $\deg_P(v)\le\deg_G(v)$, we obtain
\begin{equation}\label{eq:trim}
 \E(\rho(G)-e(T))\le 3Cm+nC(\mathrm e C/D)^D=O_C(n/L).
\end{equation}

\section{Stability and matching of growing tree shapes}\label{sec:counts}

\subsection{The effect of the reservoirs}
Let $\lambda=\E W(U_1,U_2)$. If $\lambda=0$, all off-diagonal edges are absent almost surely, and
Theorem~\ref{thm:kernel} follows. Suppose $\lambda>0$, and set $R=\lceil L^3\rceil$. This radius is used only in the
analysis.

\begin{lemma}\label{lem:diam}
The probability that $T$ has a component of diameter greater than $R$ is at most $n^{-10}$ for all sufficiently large
$n$ depending on $W$.
\end{lemma}
\begin{proof}
Within each $\mathcal R_i$ the kernel values are independent, since they involve disjoint pairs of types. Each is in
$[0,C]$ with mean $\lambda$. If $S_i$ is their sum, convexity of $e^{-x/C}$ on $[0,C]$ gives
\[
 \Prob(S_i<m\lambda/3)
 \le \exp\left(\frac{m\lambda}{3C}
       -\frac{(m-1)(1-e^{-1})\lambda}{C}\right)
 \le e^{-m\lambda/(12C)}
\]
for $m\ge6$, by applying Markov's inequality to $e^{-S_i/C}$. We take a union bound over $i$. No independence between
these sums is needed.

Condition on all types with $S_i\ge m\lambda/3$ for every $i$, and on all unreserved trials. Now $P$ is fixed. Distinct
marks depend on disjoint sets of remaining trials, hence are independent. Vertex $i$ is unmarked with probability at
most $e^{-S_i/n}$. Each pair of endpoints in $P$ determines at most one simple path. Survival of any path of length $R$
requires every vertex of that path to be unmarked. Thus the failure probability is bounded by
\[ n\exp(-m\lambda/(12C))+n^2\exp(-Rm\lambda/(3n)) . \]
By \eqref{eq:scales} the second exponent has magnitude of order $\lambda L^2$ and the first of order $(\lambda/C)n/L$,
proving the claim.
\end{proof}

\subsection{Changes of edges and roots}
The main difficulty is that after a local edge change the smallest label in a component may be far from the edit.

\begin{lemma}\label{lem:change}
Suppose $G,G'$ differ on $J$ unordered pairs and both trimmed forests have all component diameters at most $R$. Then for
every code $\tau$,
\[ |N_\tau(G)-N_\tau(G')|\le 2(R+1)(8D+4)J . \]
\end{lemma}
\begin{proof}
First compare the edge sets of the two trimmed forests. Inserting an unreserved edge changes at most two Kruskal edges.
To see this, compare the old and new scans at each prefix. The component partition in the new scan is the old one with
the two endpoint classes joined if the new edge has been seen. This follows since each scan spans its prefix. A
previously rejected edge stays rejected. Of the previously accepted edges, only one can become redundant, namely the
edge that first makes the endpoints connected in the old scan after the insertion. Reverse the comparison for deletion.

For one edge added to or removed from a forest, the degree test can change only at its endpoints, and then only between
degrees $D$ and $D+1$. Apart from the edited edge, at most $D$ common incident edges per endpoint can be affected. Apply
this bound through the intersection of the two Kruskal forests. A reserved edit can change just one mark, affecting at
most $D$ edges after degree trimming. Summing over input edits gives $|E(T)\triangle E(T')|\le (8D+4)J$, with room in
the constant. No diameter condition was used in this step.

Now pass from each trimmed forest to their common subforest by deletions only. Distances in each surviving component are
unchanged. For one deletion, orient the edge as parent $x$ to child $y$ before the cut. In the component retaining the
old root, only the path from $x$ to that root can change its bottom-up decisions. In the detached component, rerooting
reverses only the path from $y$ to its new minimum. Every subtree hanging off these paths has the same root and children
and returns the same open code or the same closure. At each vertex on the two paths the indicator that a piece of type
$\tau$ closes there changes by at most one. This includes closures forced at roots. Each path contains at most $R+1$
vertices. Summing along the two deletion sequences proves the result.
\end{proof}

\begin{proof}[Proof of Theorem~\ref{thm:kernel}]
Generate $G$ from $n$ independent blocks. Block $i$ contains $U_i$ and independent uniform variables for the pairs $ij$
with $j>i$. A pair is present when its variable lies below the conditional edge probability. Resampling one block may
change pairs on either side of $i$, since its type has changed, but all changed pairs are incident to $i$. The number
$J_i$ of changes is at most the sum of the old and new degrees of $i$, so $\E J_i^2\le4(C+C^2)$ by binomial domination.

Write $V=N_\tau(G)$ and $V^{(i)}$ for its value after that resampling. For the filtration $\mathcal F_i$ revealing
blocks through $i$, the successive martingale differences are $\E[V-V^{(i)}\mid\mathcal F_i]$. Orthogonality and
conditional Jensen give $\Var V\le\sum_i\E(V-V^{(i)})^2$. By Lemmas~\ref{lem:diam} and~\ref{lem:change}, using
$|V-V^{(i)}|\le n$ on the bad event, we have
\[
 \Var V\le n\left(4(C+C^2)[2(R+1)(8D+4)]^2+2n^{-10}n^2\right)
 =O_C(nD^2(R+1)^2).
\]
This bound is uniform over the tree codes.

There are at most $\sum_{j=1}^K4^j=O(n^{1/8})$ codes since a tree on $j$ vertices uses $2j$ symbols and $K=\lfloor
H/16\rfloor$ eventually. The two copies have the same expected counts, so Cauchy--Schwarz gives
\[
 \sum_\tau |\tau|\,\E|N_\tau(X)-N_\tau(Y)|
 \le K\sum_\tau\sqrt{2\Var N_\tau(X)}
 =O_C(K n^{5/8}D(R+1))=o(n/L).
\]
Equations \eqref{eq:loss}, \eqref{eq:scales} and \eqref{eq:trim} now give the first bound in \eqref{eq:sides}. The
second was proved in Section~\ref{sec:upper}. For every $B\le z\le M$,
\[ |z-\rho(X)|\le \rho(X)-B+(M-\rho(X))_+ . \]
The same right side bounds $M-Z$. This proves \eqref{eq:ker}. For fixed $C$, the value of $\lambda>0$ affects only how
large $n$ must be in Lemma~\ref{lem:diam}.
\end{proof}

\section{The rank of the homogeneous random graph}\label{sec:rank}

It remains to turn a random rank into the constant in Theorem~\ref{thm:er}. The following finite bound comes from
resampling the edges incident to a single vertex. It works at $c=1$ as well as on either side of the transition.

\begin{proposition}\label{prop:rank}
For $n\ge1$, $0\le c\le n$ and $G\sim G(n,c/n)$, put $A=(1+2c)^2$. If $0<\delta<1/2$ and $n\delta^7\ge A$, then
\[ \E\left|\rho(G)/n-\alpha(c)\right|\le3\delta . \]
\end{proposition}

\subsection{A conditional product}
Fix $0<z<1$, put $u=1-z$ and $p=c/n$, and let $C_i(G)$ be the component of $i$. Define
\[
 P(G)=\frac1n\sum_i z^{|C_i(G)|},\qquad
 T(x)=z e^{c(x-1)},\qquad F(x)=x-T(x).
\]
Fix a vertex $v$. Remove its incident edges, retaining $v$ as an isolated vertex in the resulting graph $H$. Put
$P_0=P(H)$.

\begin{lemma}\label{lem:product}
Conditional on $H$ we have
\begin{align*}
 \left|\E[z^{|C_v(G)|}\mid H]-T(P_0)\right|
      &\le p+np^2(1+1/u),\\
 \E[|P(G)-P_0|\mid H]&\le (1+c)/(nu).
\end{align*}
\end{lemma}
\begin{proof}
Each component of $H$ other than $\{v\}$ joins $v$ independently, with probability $1-(1-p)^k$ for a component of order
$k$. Thus the conditional expectation in the first line is $z$ times the product of
\[ B_k(y)=y+(1-y)(1-p)^k,\qquad y=z^k \]
over these components. Inserting the missing singleton factor costs at most $p$. Replacing each factor by
$\exp(-pk(1-y))$ then gives $T(P_0)$, since the sum of $k(1-z^k)$ over all components is $n(1-P_0)$.

For the error of one replacement, hold $y=z^k$ fixed and set $w=p(1-y)$. Starting with $B_0(y)=1$ we have
\[ 0\le B_{j+1}(y)-(1-w)B_j(y)=wy(1-(1-p)^j)\le jyp^2. \]
Since $1-w\le e^{-w}\le1/(1+w)$, the difference $e^{-w}-(1-w)$ is at most $w^2$. Comparing the recursions for $B_j(y)$
and $e^{-jw}$ for $0\le j<k$ gives $|B_k(y)-e^{-kw}|\le kp^2(1+ky)$. Now $kz^k\le\sum_{j=0}^{k-1}z^j\le1/u$. Telescoping
the product of factors in $[0,1]$ proves the first bound.

Joining components only decreases $P$. Each affected component of $H$ of order $k$ loses at most $kz^k\le1/u$ in its
contribution to $nP$. At most $1+\deg_G(v)$ components are affected, which proves the second bound.
\end{proof}

\subsection{Averaging the residual}
There is exactly one $t=t(z)$ in $[0,1]$ with $t=T(t)$. Indeed $F(0)<0$ and $F(1)=u>0$. For any root $t$, concavity puts
$F$ above the chord from $(t,0)$ to $(1,u)$ on $[t,1]$ and below its extension on $[0,t]$. Thus
\begin{equation}\label{eq:chord}
 u|x-t|\le |F(x)|,\qquad 0\le x\le1 ,
\end{equation}
which also gives uniqueness.

For $a,x\in[0,1]$, the function $S(x,a)=F(x)(a-T(x))$ is $(1+2c)$-Lipschitz in $x$. Both factors have absolute value at
most one and $T$ is $c$-Lipschitz. Write $a_v=z^{|C_v(G)|}$. Freezing $x$ at $P_0$ in $S(x,a_v)$ and using
Lemma~\ref{lem:product}, we obtain
\[
 \E S(P(G),a_v)
 \le p+np^2(1+1/u)+(1+2c)\frac{1+c}{nu}
 \le \frac{A}{nu}.
\]
The point of the extra factor $F(x)$ is that the average of $S(P(G),a_v)$ over vertices is exactly $F(P(G))^2$. Hence by
\eqref{eq:chord} and Cauchy--Schwarz,
\begin{equation}\label{eq:res}
 \E F(P(G))^2\le A/(nu),\qquad
 \E|P(G)-t(z)|\le\sqrt{A/(nu^3)} .
\end{equation}

\begin{proof}[Proof of Proposition~\ref{prop:rank}]
The function $\phi(x)=xe^{c(1-x)}$ maps $[0,q]$ increasingly onto $[0,1]$. In fact $\phi(q)=1$, and $\phi(x)<1$ on
$[0,q)$ by continuity and minimality of $q$. For $0<x<q$, $1>\phi(x)\ge x(1+c(1-x))$ implies $cx<1$, so $\phi'(x)>0$.
Consequently $t(\phi(x))=x$ on this interval. Counting each component once and then using this change of variables gives
\[
 \int_0^1\frac{P(G)}z\,dz=1-\frac{\rho(G)}n,\qquad
 \int_0^1\frac{t(z)}z\,dz=\int_0^q(1-cx)\,dx=q-\tfrac12 cq^2.
\]
Both integrands on the unit interval lie in $[0,1]$ since $P(G),t(z)\le z$. Thus the two endpoint intervals of length
$\delta$ together contribute at most $2\delta$ to the expected absolute difference. On $[\delta,1-\delta]$,
\eqref{eq:res} gives $\E|P(G)-t(z)|\le\sqrt{A/(n\delta^3)}\le\delta^2$. Dividing by $z\ge\delta$ and integrating costs
at most $\delta$ more.
\end{proof}

\begin{proof}[Proof of Theorem~\ref{thm:er}]
Use the constant kernel $W=c$ in Theorem~\ref{thm:kernel} and take $\delta=(A/n)^{1/7}$ in Proposition~\ref{prop:rank}
for large $n$. The resulting rank error $3n\delta$ is $o(n/L)$. Also $\E e(X)=c(n-1)/2$ and $\Var e(X)\le cn/2$, and
similarly for $Y$. The identity for $d$ and the triangle inequality prove \eqref{eq:main}. Divide by $n$ and apply
Markov's inequality for the probability statements.

For $c\le1$ and $0\le x<1$, $e^{c(x-1)}\ge1+c(x-1)\ge x$ with at least one strict inequality. Hence $q=1$. For $c>1$ the
derivative of $e^{c(x-1)}-x$ at $1$ is positive, so $0<q<1$. Strict convexity of $1/x$ gives
\[ c=\frac1{1-q}\int_q^1\frac{dx}{x}>\frac2{1+q}. \]
It follows that $\beta(c)=(1-q)(c(1+q)-2)>0$.
\end{proof}

\section{Matching from local statistics}\label{sec:cells}

We now prove Theorem~\ref{thm:local}. Two arbitrary forests chosen from the inputs can have unrelated shapes, even when
their ranks agree. We will choose the pieces on both sides by the same rule, with the expected count of each type
determined by a bounded neighbourhood. We first fix the parameters of one trial. The next section explains how the
algorithm tries sufficiently many choices within its time bound.

\subsection{Cells from delayed growth}
In this section and the next, $K,Q\ge1$ and $D\ge0$ are new integer parameters, $m=KQ$, and $B_j(x)=B_j^G(x)$. Give
every vertex $u$ an independent digit $a(u)$ uniform in $\{0,\ldots,m-1\}$. Its arrival time at $x$ is
\[ a(u)+Q\operatorname{dist}_G(u,x), \]
with infinite time outside its component. Assign $x$ to the unique earliest source and leave it unassigned in case of a
tie. The cell $C_u$ consists of the vertices won by $u$. Any winner has distance less than $K$ by comparison with $x$
itself. Moreover $u$ wins at every vertex of every shortest path from $u$ to a vertex that it wins. A competitor
arriving there no later would also arrive at the endpoint no later. Thus every nonempty cell is connected and contains
its centre.

Keep a nonempty cell $C_u$ only when $|B_{4K}(u)|\le D$. A kept cell offers a spanning tree of its induced graph. Put
\[
 S=\sum_{\text{kept }u}(|C_u|-1),\qquad
 T=\#\{x:|B_{5K}(x)|>D\}.
\]
The uncovered vertices include those in discarded cells.

\begin{lemma}\label{lem:cellloss}
For every integer $r\ge1$,
\[ \rho(G)-\E S\le T+n\left(\frac{(DK)^2}{m}+\frac rK+\frac1r\right). \]
\end{lemma}
\begin{proof}
Outside the exceptional set counted by $T$, any winning source passes the size test since $B_{4K}(u)\subseteq
B_{5K}(x)$. There are at most $D$ potential winners at $x$. For two distinct sources, equality of the two arrival times
prescribes at most one value of the second digit given the first. A union bound costs at most $D^2/m\le(DK)^2/m$ per
such vertex.

A nonempty cell requires its source $u$ to win at itself. Then $a(u)<a(v)+Qr$ for every other $v\in B_r(u)$. The event
$a(u)<Qr$ has probability at most $r/K$. From any remaining winning assignment, subtract $Qr$ from the digit at $u$.
This injection makes that digit the strict minimum on $B_r(u)$, an event of probability at most $1/|B_r(u)|$ by
symmetry. If the component of $u$ has order $s_u$,
\[ \frac1{|B_r(u)|}\le\frac1{s_u}+\frac1r , \]
since a ball missing part of its component contains a path of length $r$. Summing $1/s_u$ gives $k(G)$. The identity
$\rho(G)-S=\#\{\text{uncovered vertices}\}+\#\{\text{kept cells}\}-k(G)$ now proves the bound.
\end{proof}

\subsection{The type counts}
Generate templates by listing all binary square matrices of orders through $D$ in order of size and lexicographically
within a size. Ignore the diagonal and take the union of each matrix with its transpose. Keep precisely the positive
orders for which every Boolean labelling constant along edges is constant on the vertices. This tests connectivity,
since the indicator of one component witnesses failure in a disconnected graph. Allow repeated isomorphism types. A kept
cell takes the first row isomorphic to its induced graph, ignoring the centre.

Write $b$ for the number of rows, $I_{ut}$ for the indicator that $u$ supplies row $t$, and $w_t$ for the row order
minus one. Set
\[ N_t=\sum_u I_{ut},\qquad \mu_t=\E N_t,\qquad S=\sum_t w_t N_t . \]
For a centre failing the size test set $A_u=\varnothing$. Otherwise let $A_u$ be the vertex set of $B_{2K}(u)$. Each
indicator reads only digits in $A_u$, since any possible member lies within $K-1$ steps of $u$ and any contender lies
within $K-1$ steps of that member. All the required distances and the size test are determined by $B_{4K}(u)$. If $A_u$
meets $A_v$, then $v\in B_{4K}(u)$. Hence each nonempty $A_u$ meets at most $D$ sets, including itself.

\begin{lemma}\label{lem:digits}
One can fix the digits deterministically so that $|N_t-\mu_t|\le\sqrt{bnD}$ for all $t$. For fixed parameters this takes
$O(n+1)$ word operations given the adjacency matrices, neighbour lists and degrees.
\end{lemma}
\begin{proof}
Indicators on disjoint sets of digits are independent. Each covariance is at most one. Consequently
\[ \E\sum_t(N_t-\mu_t)^2=\sum_t\Var(N_t)\le bnD . \]
Fix digits in label order, taking the least digit minimizing the conditional expectation of this sum. The original
targets $\mu_t$ remain fixed. The average over choices is the previous conditional expectation. At the end the sum of
squared deviations is at most $bnD$, proving the count bound.

For the time bound, let a subscript $*$ denote conditioning on the current prefix of digits. Unfixed digits remain
independent, so the objective is
\begin{equation}\label{eq:cache}
 \sum_t\left[\sum_u\sum_{v:A_u\cap A_v\ne\varnothing}
 \Cov_*(I_{ut},I_{vt})+\left(\sum_u\E_* I_{ut}-\mu_t\right)^2\right].
\end{equation}
Maintain both sums inside the brackets for each $t$. Enumerate assignments on at most $2D$ digits for a joint entry,
overwriting any fixed digits. This gives both marginal indicators and their product on each assignment. Means have
denominators dividing $m^D$, and joint terms and products of means have denominators dividing $m^{2D}$.

Build reverse lists of all centres reading each digit. A digit lies in at most $D$ read sets, since the centres reading
it are mutual partners. To test a candidate digit, update the rows of these centres and their partners, at most $D+D^2$
rows, including both orders of each affected covariance. Concatenate the corresponding lists, removing duplicates by
flags reset on the visited entries. Compare candidate totals and retain those of the best choice.

For a ball search, check a vertex's degree before expanding its neighbour list. Stop if the degree exceeds $D$ at a
vertex to be expanded or the ball exceeds $D$. Either event certifies failure of the size test. For an accepted centre
store the layers through radius $4K$ and the reverse searches through radius $K$ at potential cell members. These
smaller balls are contained in the accepted ball. For fixed parameters this takes bounded work per centre, as does
testing every template and every possible image list. All operations above thus take linear total work for fixed
parameters. Section~\ref{sec:price} makes the dependence on the parameters explicit.
\end{proof}

\subsection{From counts to a trial score}
Apply the digit rule separately to each input. For each row, pair the first $\min(N_t^X,N_t^Y)$ cells on either side in
order of centre label. For each isomorphism from the template to a cell, list the images of the template vertices in
increasing order of their template labels. Use the lexicographically least such list and pair corresponding positions.
Match unused vertices in increasing order. One spanning tree per matched template pulls back to a common forest under
this bijection, of size
\[ V=\sum_t w_t\min(N_t^X,N_t^Y). \]
Different templates can contribute simultaneously since the cells on each side are disjoint. The trial needs to store
only $V$ and the bijection.

\begin{lemma}\label{lem:trial}
Under the deterministic hypothesis of Theorem~\ref{thm:local}, for every $\varepsilon>0$ there is a fixed triple
$(K,Q,D)$ for which $V\ge\max\{\rho(X_n),\rho(Y_n)\}-\varepsilon n$ eventually.
\end{lemma}
\begin{proof}
Choose $0<\eta<\min\{1,\varepsilon/5\}$, then $r$ and $K$ so that $1/r$ and $r/K$ are below $\eta$. Finitely many types
at radius $5K$ carry limiting mass greater than $1-\eta$. Take $D$ at least their largest order. Eventually $T\le\eta n$
on each side. Choose $Q$ so large that $(DK)^2/(KQ)<\eta$. Lemma~\ref{lem:cellloss} makes each expected deficit at most
$4\eta n$.

The expected indicator for a template is a bounded function of the rooted $4K$-ball, invariant under rooted isomorphism
since the digits are independent and uniform. It vanishes on balls of order exceeding $D$, leaving only finitely many
types. Local convergence gives $|\mu_t^X-\mu_t^Y|=o(n)$ for each fixed $t$. Lemma~\ref{lem:digits} places both counts
within $O(\sqrt n)$ of their means. Their minimum therefore differs from either mean by $o(n)$. Summing over the fixed
table gives $V=\E S_X+o(n)=\E S_Y+o(n)$, as required.
\end{proof}

\section{A uniform quadratic schedule}\label{sec:price}

We must pay for deciding which parameters to use, even if evaluating a proposed trial in full would be prohibitive. Use
the bijection
\[
 P(x,y)=
 \begin{cases}
 y^2+x & \text{if }x<y,\\
 x^2+x+y & \text{if }x\ge y
 \end{cases}
 \qquad (x,y\in\mathbb N_0)
\]
and give $(K,Q,D)$ index $i=P(K-1,P(Q-1,D))$. For each $h$, the pairs with $\max\{x,y\}=h$ fill the interval from $h^2$
to $(h+1)^2-1$ exactly once. In particular the decoded coordinates before adding one are at most $i$.

\begin{lemma}\label{lem:price}
There are explicit integers $c_i$ for which an admitted trial costs at most $(n+1)(c_i+1)$ units. Testing the admission
condition
\begin{equation}\label{eq:guard}
 (n+1)(c_i+1)\le\lfloor n^2/2^{i+1}\rfloor
\end{equation}
takes $O(n+1)$ word operations for $0\le i<n$, uniformly in $i$.
\end{lemma}
\begin{proof}
Use indexed arrays with a unit paying for a bounded number of operations on words of $O(\log(n+2))$ bits. The following
bounds specify one choice of $c_i$ and the cost of each part of the trial. Put $B=(D+1)2^{D^2}$, an upper bound on the
number of raw matrices, and set
\begin{align*}
 H&=4K(D+D^2)+DK(D+D^2), & J&=3D+3D^2,\\
 R&=(D+1)m^{2D}, & V_0&=R+2m(D+D^2)R,\\
 C_0&=(B+1)(D+1)^D(D+1)^2, & U&=B(1+2^D)(D+1)^2 .
\end{align*}
The layer searches cost at most $H$ per centre. For $D=0$ no cells are kept and we omit the searches. Otherwise each
layer visits at most $D$ retained vertices and at most $D^2$ neighbour entries before the cutoff, with immediate
rejection of an oversized initial ball. Building incidence and partner lists costs at most $D+D^2$ visits per centre,
the reverse visits at a digit at most $D+D^2$, and its update list at most $D+D^2$, giving $J$. For one type, computing
a centre's mean and at most $D$ joint entries takes at most $R$ assignments. The bound $V_0$ includes this
initialization plus old and new rows for all $m$ candidate digits on the affected lists. Trying all image lists for a
cell costs at most $C_0$ using pairwise tests of distinctness and adjacency. Generating matrices and testing all Boolean
cuts costs at most $U$.

Take
\begin{align*}
 E_0&=2\big((D+1)^2(K+1)^2+C_0+(m+1)(D+1)+1\big),\\
 A_0&=(m+1)(B+1)+E_0+C_0+6(D+1),\\
 c_i&=(i+1)^2+(K+Q+D+1)^2+U+B+m^{2D}\\
    &\qquad +2\big(H+J+A_0+BV_0E_0\big).
\end{align*}
Here $E_0$ allows two indicator tests per assignment, comparing arrivals on stored layers, looking up types and doing
moment arithmetic. The term $A_0$ covers digit selection, final lookup, placement into buckets in centre order, matching
and scanning unused labels. The factor two in $c_i$ covers both graphs. The remaining terms allow setup and bound the
size of the tables and the common denominator. These counts imply the stated linear bound for a fixed admitted index.

By \eqref{eq:guard}, $B,m^{2D}\le n$ on admission. After scaling by $m^{2D}$ the conditional objective \eqref{eq:cache}
is an integer between zero and $bn^2m^{2D}\le n^4$. Intermediate signed sums also have polynomial size. For example,
there are at most $n^2$ covariance terms per type, each bounded in magnitude by the common denominator after scaling.
Thus a bounded number of words suffices, including for the products.

For the test itself, cap the arithmetic for $c_i$ at $n$. This preserves the decision, since a price of $n$ already
fails. Addition and multiplication of nonnegative integers commute with this cap if the result is also capped. To
compute a power it suffices to multiply at most $n$ times. For bases zero and one distinguish exponent zero, and for
bases at least two use $2^n\ge n$. Exponents such as $2D$ and $D^2$ can be computed exactly in a bounded number of
words. The number of expressions is fixed. Two index splits by successive squares and the capped arithmetic take
$O(n+1)$ work.
\end{proof}

\begin{proof}[Proof of Theorem~\ref{thm:local}]
Build the two arrays of neighbour lists and degrees in one pass over each matrix. Test the indices $0\le i<n$ in order,
obtaining the allowances by successive halving. Run precisely the admitted trials. Start with the identity and score
zero, replacing the stored permutation and score only on strict improvement. Finally scan the aligned intersection,
keeping each edge that joins distinct components. This gives a maximal forest in the intersection, pulled back to the
first graph. It has at least the stored score because a common forest of that size exists under the stored permutation.

The tests cost $O(n^2)$ by Lemma~\ref{lem:price}. The trial allowances sum to at most $n^2$ by the geometric series. The
last scan costs $O(n^2)$ by the union-by-size argument of Section~\ref{sec:direct}. Use the empty output if $n=0$. Each
fixed index is eventually admitted because its linear cost is eventually below its quadratic allowance. Apply
Lemma~\ref{lem:trial} at each fixed tolerance. The output cannot exceed either rank, proving both deterministic limits.

For random inputs, suppose along a subsequence that the probability of a normalized deficit at least $\varepsilon>0$ on
either side is bounded below by $\eta>0$. Enumerate the tests that each empirical frequency differs from its limit by
less than $1/h$, for each graph, radius, finite rooted type and positive integer $h$. These tests form a countable list.
For every fixed initial segment the probability of any failure tends to zero. Choose increasing orders from the
subsequence so that at the $j$th choice the first $j$ tests fail with probability less than $\eta$ in total. There is an
outcome passing those tests with deficit at least $\varepsilon n$. The chosen deterministic pairs have the prescribed
local limit. The deterministic proof applies along any increasing sequence of orders, a contradiction.
\end{proof}

\subsection{Scale of the guarantee}
The schedule proves an asymptotic assertion and is deliberately conservative. For example, $i=17$ gives
$(K,Q,D)=(2,1,2)$ and $c_{17}=935451272$. Substitution in \eqref{eq:guard} gives the first admissible order
$245\,222\,938\,509\,313$ for this trial alone. On three vertices no trial is admitted. For the paths with edges
$\{01,02\}$ and $\{01,12\}$ the identity then preserves one edge, whereas exchanging $0$ and $1$ preserves both. These
examples concern the local schedule. The direct matcher in Section~\ref{sec:direct} has no such search.

\section{Independent graphs with different laws}\label{sec:types}

The local theorem concerns forest size. Proposition~\ref{prop:excess} turns this into an overlap statement under an
additional sampling condition.

\begin{corollary}\label{cor:limit}
Suppose $X_n,Y_n$ are independent and their empirical frequencies converge in probability to the same locally finite
rooted law. Assume $\Prob(e(X_n)>An)=o(1)$ for fixed $A$, and assume \eqref{eq:thin} for $Y_n$ with fixed $C$. For the
permutation $\pi_n$ from Theorem~\ref{thm:local}, both $Z_{\pi_n}/n$ and $M/n$ converge in probability to
\[ 1-\E\big[1/|\mathcal C_o|\big], \]
where $\mathcal C_o$ is the component of the root in the limit and $1/\infty=0$.
\end{corollary}
\begin{proof}
The normalized component count is the vertex average of reciprocal component size. Replace the reciprocal by zero above
size $h$. The error is at most $1/h$, and the truncated term is read from the radius-$h$ ball. If the ball contains at
most $h$ vertices then it is the whole component, since otherwise it contains a path of length $h$. Only finitely many
nonzero types remain. Convergence of their frequencies and then $h\to\infty$ give the limit of each normalized rank. Use
$e(F_n)\le Z_{\pi_n}\le M$ and the upper and lower bounds.
\end{proof}

\begin{corollary}\label{cor:types}
Consider two independent finite-type kernel graphs, possibly with different type sets, probabilities and symmetric
matrices. In each model let $\mu_j$ denote the type probabilities and $W_{ij}$ the entries of its fixed kernel. Suppose
that in both models $\sum_j W_{ij}\mu_j=c$ for every type $i$ of positive probability, with the same $c$. Then
$Z_{\pi_n}/n$ and $M/n$ tend to $\alpha(c)$ and $d/n$ tends to $\beta(c)$, in probability and in $L^1$.
\end{corollary}
\begin{proof}
We recall the one-root and two-root exploration argument of Bollob\'as, Janson and Riordan \cite[Lemmas 11.4 and
11.5]{BJR}. Condition on typical type counts $n_j=n\mu_j+o(n)$, which hold almost surely along a sequence of initial
segments of independent types. Explore from one or two independent uniform roots to a fixed radius, stopping after $h$
discovered vertices. The root types have the limiting law $\mu$ and two roots coincide with probability $1/n$. For a
vertex of type $i$ the numbers of new neighbours have independent binomial laws with parameters $n_j-O(h)$ and
$W_{ij}/n$, given the exploration so far. For fixed $h$ these converge in total variation to independent Poisson laws of
means $W_{ij}\mu_j$. One may see this directly by pointwise convergence of the masses to a probability distribution.
Extra edges within the explored set, including collisions between two explorations, have total probability $O(h^2/n)$
before stopping. This includes testing edges between boundary vertices for the induced balls.

Thus the bounded explorations converge to one or two independent multitype branching trees stopped by the same rule. Let
$h$ tend to infinity, using local finiteness of those trees, and average over the types. For any fixed ball, the
probability of seeing it at one root gives the mean empirical frequency. The probability at both roots gives its second
moment. The limiting independence makes the variance vanish.

A parent of type $i$ has independent Poisson numbers of children of the various types, with means $W_{ij}\mu_j$. Its
total is Poisson with mean $c$, regardless of type. By induction over generations, forgetting the types gives the
ordinary Poisson($c$) branching tree. The constant kernel has the same limit, so Proposition~\ref{prop:rank} and the
reciprocal-size argument identify the common normalized rank limit as $\alpha(c)$.

Each edge count divided by $n$ tends to $c/2$ by conditioning on the empirical type counts. Indeed these proportions
tend to $\mu_j$, the conditional mean divided by $n$ tends to $\frac12\sum_{i,j}\mu_iW_{ij}\mu_j$, and the conditional
variance of the count is $O(n)$. Apply Corollary~\ref{cor:limit} and the formula for $d$. Domination by an ordinary
sparse binomial edge count gives bounded second moments after normalization, hence uniform integrability of all three
quantities.
\end{proof}

For instance one input can have a single type, and the other two equally likely types with within-type kernel $2c$ and
between-type kernel zero. The second graph has no edges across its type partition. Its leading overlap with the
independent first graph is nevertheless the same as for two homogeneous samples.

\section{Scope of the formal verification}\label{sec:lean}

The written proofs above can be read independently of the formalization. We give the main declaration names to specify
what was checked. The proofs use Lean 4.36.0 with Mathlib at revision \texttt{fc4f59e577fe}. Comparator checked the
proof terms against separately specified targets. The transitive axiom checks reported only subsets of \texttt{propext},
\texttt{Quot.sound} and \texttt{Classical.choice}.

\subsection{Probability and rank}
The formal model integrates over a finite law of labelled simple graphs. For $G(n,c/n)$ this law agrees on every test
function with independent unordered pair trials. For a bounded measurable kernel it is obtained by integrating the
conditional edge law over the product type space. Independent inputs use a product of graph laws. The namespace
\texttt{Forest.Profile} contains \texttt{residual\_square} and \texttt{rank\_rate} for the estimate of
Section~\ref{sec:rank}, and \texttt{overlap\_limit}, \texttt{edit\_limit} and \texttt{subcritical\_limits} for the
optimum. The excess bounds include \texttt{Forest.forest\_upper} and \texttt{Forest.Profile.gain\_rate}. These
declarations state the conclusions. The auxiliary estimates in the written and formal proofs need not agree term by
term.

\subsection{The direct algorithm}
In \texttt{Direct}, \texttt{matrix\_match} relates the two matrices to the permutation and the paired score. The
declaration \texttt{achieved\_rate} bounds the sum of the two absolute errors in \eqref{eq:ker} by
\[ \bigl(10000+100(C+1)+(C+1)^2\bigr)\err_n \]
eventually for each fixed kernel. The targets \texttt{achieved\_gap} and \texttt{achieved\_homogeneous} concern the
optimization gap and the two overlaps centred at $n\alpha(c)$, respectively. The estimate for the finite edit error in
\eqref{eq:main} follows in the text from the edge count and the overlap estimate.

\subsection{The local algorithm}
In \texttt{Forest.Cells.Run}, \texttt{algorithm} gives common-forest validity on every input, the work bound, and the
two convergence results of Theorem~\ref{thm:local}. The declaration \texttt{unique} identifies the catalogue and
placement choices specified by the construction. The finite-type application in Section~\ref{sec:types} is a deduction
in this paper and is outside these targets.

\subsection{Cost model}
A unit of work represents a bounded number of indexed word operations. The direct matcher has at most $128n^2$ such
charges by \texttt{Direct.quadratic\_work}. The local construction has at most $2026n^2$ by
\texttt{Forest.Cells.Run.algorithm}. The direct account includes key comparisons, reference movements and label changes,
and omits optional rescoring. The local account includes the capped admission tests and final scan. Translating these
charges into word operations uses the array implementations described above. Neither bound measures evaluation of Lean
definitions or running time of the
\href{https://github.com/vzhu08/math-results/blob/5e73094a294451772ffee1d289c3ccb4a7d3238f/results/graph-alignment/forest.py}{Python reference implementation}
of the direct matcher.

\end{document}